\documentclass[12pt]{article}
\usepackage{fullpage}
\usepackage{epsf,epsfig,amsfonts,amsgen,amsmath,amstext,amsbsy,amsopn,amsthm,amssymb,epstopdf,tikz,mathrsfs}
\usepackage{comment}
\usepackage{ebezier,eepic,mathtools,dsfont,lmodern}
\usepackage{enumitem}
\usepackage{textcomp}
\usepackage{color,colordvi}
\usepackage{multirow}
\usepackage{url}
\usepackage{graphicx}
\usepackage{epsf}
\usepackage[format=hang, margin=10pt]{caption}
\usepackage{lmodern}
\usepackage{cite}
\newtheorem{theorem}{Theorem}[section]
\newtheorem{proposition}[theorem]{Proposition}

\newtheorem{lemma}[theorem]{Lemma}

\newtheorem{question}[theorem]{Question}

\theoremstyle{definition}

\newtheorem{remark}[theorem]{Remark}

\newcommand{\GP}{\operatorname{GP}}

\begin{document}

\title{Density of Genus-Polynomial Zeros for Bouquets and Dipoles }

\author{Yichao Chen\thanks{School of Mathematics, SuZhou University of Science and Technology, Suzhou 215009, P.R. China. Email: chengraph@163.com.}\,
\qquad
Yan Yang\thanks{School of Mathematics and KL-AAGDM, Tianjin University, Tianjin 300354, P.R. China. Email: yanyang@tju.edu.cn.} \,}

\date{}

\maketitle

\begin{abstract}
In 1997, Stahl asked whether the union of the zeros of
the genus polynomials of bouquets, and respectively of dipoles, is dense
in the negative real axis. Despite extensive research on the zeros of other graph polynomials, density results for genus polynomials remain relatively rare.  In this paper, we give affirmative answers to Stahl's questions on bouquets and dipoles.


\end{abstract}

\section{Introduction}
The density of zeros of graph polynomials has attracted considerable attention. Most notably, Sokal's theorem~\cite{Sokal2004} establishes that the chromatic roots of graphs are dense in the whole complex plane. Similar phenomena hold for other graph polynomials: Brown, Hickman, and Nowakowski~\cite{BrownHickmanNowakowski2004} showed that the zeros of independence polynomials are dense in the complex plane, with their real zeros dense in $(-\infty,0]$, and that these density properties persist for well-covered and comparability graphs; Ok and Perrett~\cite{OkPerrett2018} proved that the real zeros of the Tutte polynomial are dense in certain regions of the real plane, including a region of positive area. For restricted graph classes, Perrett and Thomassen~\cite{PerrettThomassen2018} proved that the chromatic roots of planar graphs are dense in $[32/27,4]$, except possibly in a small interval around $\tau+2$, where $\tau=(1+\sqrt{5})/2$. Together, these results illustrate the rich and varied distributional behavior of zeros of graph polynomials. In this paper, we focus on the zeros of genus polynomial.

A {\it surface} is a compact 2-dimensional manifold without boundary. In this paper, we restrict our attention to orientable surfaces, which are obtained from the sphere $\mathbb{S}_0$ by adding handles. Adding $k$ handles to $\mathbb{S}_0$ yields the orientable surface of genus $k$, denoted by $\mathbb{S}_k$.  An {\it embedding} of a graph $G$ on a surface $S$ is a map $h: G\rightarrow S$ that is a homeomorphism onto its image, such that every component of
$S-h(G)$ is a 2-cell.

Two embeddings $h: G\rightarrow S$ and $g: G\rightarrow S$ of a graph $G$ on a surface $S$ are called {\it equivalent} if there exists an orientation-preserving homeomorphism $f: S\rightarrow S$ satisfying $f\circ h=g.$ For $k\geq 0$, let $g_k(G)$ be the number of embeddings of $G$
in $S_k$, counted up to this equivalence. The polynomial
\[
    \GP_G(x)=\sum_{k\geq 0}g_k(G)x^k
\]
is called the \emph{genus polynomial} of $G$.

Since the coefficients of $\GP_G(x)$ are nonnegative and not all zero,  $\GP_G(x)>0$ for $x>0$,
and every real zero of $\GP_G(x)$ is negative. A polynomial is
\emph{real-rooted} if all its zeros are real. Since genus
polynomials have nonnegative coefficients, real-rootedness
would imply that all their zeros are negative. Stahl
\cite{Stahl1997} proved real-rootedness for several infinite
families of genus polynomials and proposed the conjecture
that the genus polynomial of every graph has only real zeros.
This conjecture was disproved in \cite{ChenLiu2010} by Chen~and Liu.
Further examples of cubic graphs with nonreal
genus-polynomial zeros were obtained by Carr, Dhaliwal, and
Mohar~\cite{CarrDhaliwalMohar2025}.

The \emph{bouquet} $B_n$
is the graph with one vertex and $n$ loops.
The \emph{dipole} $DP_n$ is the graph with two vertices
joined by $n$ parallel edges. Let $Z(\GP_G(x))$ be the set of zeros of $\GP_G(x)$, Stahl posed
the following two questions  concerning the density of the zeros of genus polynomials of
bouquets and dipoles on the negative real axis~\cite{Stahl1997}.

\begin{question}[\cite{Stahl1997}, Question 6.1]\label{question 1}
Is
 \(
  \bigcup_{n\ge 1} Z(\GP_{B_n}(x))
\)
a dense subset of \(( -\infty,0)\)?
\end{question}

\begin{question}[\cite{Stahl1997}, Question 6.2]\label{question 2}
Is
 \(
  \bigcup_{n\ge 1} Z(\GP_{DP_n}(x))
\)
a dense subset of \(( -\infty,0)\)?
\end{question}

In this paper, we give affirmative answers to both Question \ref{question 1} and  Question \ref{question 2}.

 \begin{remark}
The density of the zeros of the genus polynomials associated with the above two graph families on the interval $(-\infty,0)$ motivates us to investigate the distribution of genus-polynomial zeros in the complex plane. In subsequent work, we proved that the zeros of genus polynomials are dense in the complex plane; see \cite{ChenYang2026}.
\end{remark}

\section{Zero density of $\GP_{B_n}$}

In this section, we prove that the zeros of the genus polynomials $\GP_{B_n}(x)$ are dense on the negative real axis. Our approach is to transform the genus polynomials into
a sequence of Meixner--Pollaczek polynomials, which are orthogonal polynomials. The classical zero-distribution result for orthogonal polynomials then yield the desired density result for the zeros of
the genus polynomials

For simplicity, we write $\GP_{B_n}(x)$ as $G_n(x)$. In \cite{Gross1989}, Gross, Robbins, and Tucker proved that when $n\geq 3$ the genus polynomials of $B_n$ satisfies the following recurrence,
\begin{eqnarray}\label{eq1}
G_n(x)
=
I_n xG_{n-2}(x)+J_nG_{n-1}(x),
\end{eqnarray}
where
$$
I_n=
\frac{4(2n-1)(2n-3)(n-1)^2(n-2)}{n+1}
~~~\mbox{and}~~~
J_n=
\frac{4(2n-1)(n-1)}{n+1}.
$$
And when $n=1$ and $2$, the genus polynomials of $B_n$ are
$$
G_1(x)=1
\qquad \mbox{and}\qquad
G_2(x)=4+2x.
$$
To simplify the recurrence relation, for $n\geq 1$, we define \begin{eqnarray*}
c_n=
\frac{2^{2n-1}(2n-1)!!}{n(n+1)}
~~~\mbox{and}~~~
F_n(x)=\frac{G_n(x)}{c_n}.
\end{eqnarray*}
Since $c_n>0$, the polynomials $F_n(x)$ and $G_n(x)$ have exactly the same zeros.

\begin{proposition}\label{prop2:1}
The polynomials $F_{1}(x)=1$, $F_2(x)=1+x/2$, and $F_n(x)$ satisfy the recurrence
$$F_n(x)=F_{n-1}(x)+\frac{n(n-1)}{4}xF_{n-2}(x)~~~\mbox{for}~~~n\geq3.$$
\end{proposition}

\begin{proof} From definitions of $c_n$ and $F_n(x)$, a direct calculation gives $F_{1}(x)=1$, $F_2(x)=1+x/2$,
$$\frac{c_n}{c_{n-1}}=\frac{4(2n-1)(n-1)}{n+1}=J_n
~~~\mbox{and}~~~ \frac{I_nc_{n-2}}{c_n}=\frac{n(n-1)}{4},$$ for
$n\geq 3$. Combining these with the recurrence \eqref{eq1}, the proposition follows.
\end{proof}

We then define
$$Q_n(x)=
x^nF_n\left(-\frac{1}{x^2}\right), ~~~\mbox{for}~~~n\geq 1.$$

\begin{proposition}\label{prop2:2}
The $Q_n(x)$ is a monic polynomial of degree $n$, with $Q_{1}(x)=x$, $Q_{2}(x)=x^2-1/2$, and for $n\geq3$, $Q_n(x)$ satisfies the recurrence
\begin{eqnarray*}
Q_{n}(x)
=
xQ_{n-1}(x)
-\frac{n(n-1)}{4}Q_{n-2}(x).
\end{eqnarray*}
\end{proposition}

\begin{proof}
 From the definition of $Q_n(x)$ and Proposition \ref{prop2:1}, we compute that $Q_{1}(x)=x$, $Q_{2}(x)=x^2-1/2$, and
\begin{eqnarray}\label{eq2}
Q_n(x)
&=&
x^n
\left[
F_{n-1}\left(-\frac{1}{x^2}\right)
-\frac{n(n-1)}{4x^2}
F_{n-2}\left(-\frac{1}{x^2}\right)
\right] \nonumber\\
&=&
xQ_{n-1}(x)
-\frac{n(n-1)}{4}Q_{n-2}(x).
\end{eqnarray}
We next prove that $Q_n(x)$ is a monic polynomial by induction on \(n\).  The $Q_{1}(x)=x$ and $Q_{2}(x)=x^2-1/2$ are monic polynomials of degrees \(1\) and \(2\), respectively. Suppose that $Q_{n-1(x)}$ and $Q_{n-2}(x)$ are monic polynomials of degrees \(n-1\) and \(n-2\), respectively. Then in the recurrence \eqref{eq2}, the first term $xQ_{n-1}(x)$ is a monic polynomial of degrees \(n\) and the second term $\frac{n(n-1)}{4}Q_{n-2}(x)$ has degree \(n-2\). Thus $Q_n(x)$ is a monic polynomial of degree $n$. This completes the induction. The proof is complete.
 \end{proof}

The Meixner--Pollaczek polynomials were introduced by Meixner \cite{MJ1934}
in 1934 and independently rediscovered by Pollaczek \cite{Pollaczek1950} in 1950. They are a classical family of orthogonal polynomials with several remarkable properties, see \cite{KLS2010}.
The Meixner--Pollaczek polynomials \(P_n^{(\lambda)}(x;\phi)\) can be defined by the initial conditions
\[
P_{-1}^{(\lambda)}(x;\phi)=0,\qquad
P_0^{(\lambda)}(x;\phi)=1,
\]
and the recurrence
$$(n+1)P_{n+1}^{(\lambda)}(x;\phi)
=2\bigl[x\sin\phi+(n+\lambda)\cos\phi\bigr]
P_n^{(\lambda)}(x;\phi)
-(n+2\lambda-1)P_{n-1}^{(\lambda)}(x;\phi),
$$
where \(\lambda>0\) and \(0<\phi<\pi\).

\begin{lemma}\label{lem2:3}
For $n\geq 1$,
$$Q_n(x)=
\frac{n!}{2^n}
P_n^{(1)}\left(x;\frac{\pi}{2}\right).
$$
\end{lemma}

\begin{proof}
In the definition of the Meixner--Pollaczek polynomials, taking \(\lambda=1\) and \(\phi=\frac{\pi}{2}\), we obtain
\[
P_0^{(1)}\left(x;\frac{\pi}{2}\right)=1,\qquad
P_1^{(1)}\left(x;\frac{\pi}{2}\right)=2x,\qquad
P_2^{(1)}\left(x;\frac{\pi}{2}\right)=2x^2-1,
\]
and the recurrence relation
\[(n+1)P_{n+1}^{(1)}\left(x;\frac{\pi}{2}\right)
=2tP_n^{(1)}\left(x;\frac{\pi}{2}\right)\
-(n+1)P_{n-1}^{(1)}\left(x;\frac{\pi}{2}\right).
\]
For $n\geq 1$, we define
\[
R_n(x)=\frac{n!}{2^n}P_n^{(1)}\left(x;\frac{\pi}{2}\right).
\]
Then \(R_1(x)=x\), \(R_2(x)=x^2-1/2\) and
\(R_{n+1}(x)=xR_n(x)-\frac{n(n+1)}4R_{n-1}(x),\) i.e.,
\[R_{n}(x)=xR_{n-1}(x)-\frac{n(n-1)}4R_{n-2}(x),~~~\mbox{for}~~~n\geq 3.\]

Comparing this recurrence relation and the initial conditions with those of \(Q_n(x)\) in Proposition \ref{prop2:2}, we obtain that, for $n\geq 1$,
\[Q_n(x)=R_n(x)=\frac{n!}{2^n}P_n^{(1)}\left(x;\frac{\pi}{2}\right).\] The proof is complete.
\end{proof}

From Lemma \ref{lem2:3}, $Q_n(x)$ is a nonzero constant multiple of the
Meixner--Pollaczek polynomial $P_n^{(1)}(x;\pi/2)$. Hence, they have the same zeros. Since $P_n^{(1)}(x;\pi/2)$
is an orthogonal polynomial, the classical zero theorem for
orthogonal polynomials (see \cite{Szego1975}) implies that all
zeros of $Q_n(x)$ are real and simple.

The following classical result on the distribution
of zeros of orthogonal polynomials will be used in our proof;
see also \cite{DenisovSimon2003}.

\begin{lemma}[\cite{DenisovSimon2003}]\label{lem2:4}
Let $\{p_n\}_{n\geq1}$ be the orthogonal polynomials associated with
a determinate measure $\mu$ on $\mathbb R$. If
\(
x_0\in\operatorname{supp}(\mu),
\)
then, for every $\varepsilon>0$, there exists an integer $N\geq1$
such that, for every $n\geq N$, the polynomial $p_n$ has at least
one zero in
\(
(x_0-\varepsilon,x_0+\varepsilon).
\)
\end{lemma}

\begin{lemma}\label{lem2:5}
$$
\overline{
\bigcup_{n\geq 1} Z(Q_n(x))}=\mathbb R.
$$
\end{lemma}

\begin{proof}
From \cite{KLS2010}, the Meixner--Pollaczek polynomials are orthogonal on $\mathbb R$
with respect to the weight
\begin{eqnarray*}
w_{\lambda,\phi}(x)
=
e^{(2\phi-\pi)x}
\left|\Gamma(\lambda+ix)\right|^2.
\end{eqnarray*}
Taking $\lambda=1$ and $\phi=\frac{\pi}{2},$ we have  $$w_{1,\frac{\pi}{2}}(x)=\left|\Gamma(1+ix)\right|^2.$$

From Lemma \ref{lem2:3}, $\{Q_n(x)\}_{n\geq1}$ are orthogonal on $\mathbb R$ with the measure
\begin{eqnarray*}
d\mu(x)=C\left|\Gamma(1+ix)\right|^2\,dx,
\label{eq:measure}
\end{eqnarray*}
where $C>0$ is a constant. Since the Gamma function is analytic and nonvanishing in the right half-plane, we have
\begin{eqnarray*}
\left|\Gamma(1+ix)\right|^2>0
\qquad
\text{for every }x\in\mathbb R.
\end{eqnarray*}
Consequently,
\begin{eqnarray*}
\operatorname{supp}(\mu)=\mathbb R.
\end{eqnarray*}
And from \cite{KLS2010}, $\mu$ is determinate. Now we have established $\{Q_n(x)\}_{n\geq1}$ are orthogonal polynomials associated with a determinate measure $\mu$ on $\mathbb R$.  From Lemma \ref{lem2:4},
every point in \(\mathbb R\) is a limit point of zeros of the orthogonal polynomials $\{Q_n(x)\}_{n\geq1}$,
the result follows.
\end{proof}

\begin{theorem}
$$\overline{
\bigcup_{n\geq1}Z(\GP_{B_n}(x))}=(-\infty,0].
$$
\end{theorem}

\begin{proof}
Let $x_0<0$ be arbitrary and set
\[
t_0=\frac{1}{\sqrt{-x_0}}>0.
\]
By Lemma \ref{lem2:5}, there exist sequences of positive integers
$\{n_k\}_{k\ge1}$ and zeros $\{t_k\}_{k\ge1}$ such that
\[
t_k\in Z(Q_{n_k}(x))~(k\ge1), ~~
\mbox{and}~~
\lim_{k\to\infty}t_k=t_0.
\]
Since $t_0>0$, we have $t_k>0$ for all sufficiently large $k$. Since deleting a finite number of terms does not affect the limit of a sequence, we may assume that $t_k>0$ for every $k\ge1$. Then we define
\[
x_k=-\frac{1}{t_k^2}\qquad (k\ge1).
\]
Because $F_n(x)$ and $G_n(x)$ have the same zeros, and $Q_n(x)=x^nF_n\left(-\frac{1}{x^2}\right)$, we have
\[
x_k\in Z(G_{n_k}(x)) \qquad (k\ge1).
\]
Moreover,
\[
\lim_{k\to\infty}x_k
=\lim_{k\to\infty}\left(-\frac{1}{t_k^2}\right)
=-\frac{1}{t_0^2}
=x_0.
\]
Thus, every $x_0\in(-\infty,0)$ belongs to the closure of the union
of the zero sets of the genus polynomials, that is
$$
(-\infty,0)
\subseteq
\overline{\bigcup_{n\ge1}Z(G_n)}.
$$
Since the closure is a closed subset of $\mathbb R$, it follows that
\[(-\infty,0]
\subseteq
\overline{\bigcup_{n\ge1}Z(G_n)}.
\]

On the other hand, since all zeros of $G_n$ are negative real numbers,
we have
\[
\bigcup_{n\ge1}Z(G_n)\subseteq(-\infty,0].
\]
Therefore,
\[
\overline{\bigcup_{n\geq1}Z(G_n)}
=(-\infty,0],
\]
as required. The proof is complete.
\end{proof}

\section{Zero density of $\GP_{DP_n}$}
In this section, we prove that the zeros of the genus polynomials $\GP_{DP_n}(x)$ are dense on
the negative real axis. Our approach is to characterize the zeros of the genus polynomial of each even-order dipole in terms of the unique positive solutions of a family of equations involving inverse tangent functions. By analyzing the asymptotic behavior of these functions, we establish that these zeros are dense in the negative real axis.

Let \(s(n,k)\) be the signless Stirling number of the first kind,
\[
  E_n(x)=\sum_{k\ge 0}s(n,n-2k)x^k,~~~\mbox{and}~~~
  O_n(x)=\sum_{k\ge 0}s(n,n-2k-1)x^k.
\]
Kwak and Lee obtained  \cite{KL93} that
\[
  \GP_{DP_n}(x)
  =
  \frac{2(n-1)!}{n(n+1)}\,O_{n+1}(x).
\]
Hence
\[
  Z(\GP_{DP_n}(x))=Z(O_{n+1}(x)).
\]

\begin{lemma}\label{lem3:1}
$O_n\left(-\dfrac1{y^2}\right)=0$ if and only if ~$\sum\limits_{j=1}^{n-1}\arctan\dfrac{y}{j}
  \equiv
  \dfrac{(n-1)\pi}{2}
  \pmod{\pi}$.
\end{lemma}

\begin{proof}
It is well known that the rising factorial satisfies
\begin{equation}\label{eq3}
  t(t+1)\cdots(t+n-1)=\sum_{k=0}^{n}s(n,k)t^k.
\end{equation}
Separating the powers by parity, we have
\begin{eqnarray}\label{eq4}
  \sum_{k=0}^{n}s(n,k)t^k&=&\sum_{k\ge 0}s(n,n-2k)t^{n-2k}+\sum_{k\ge 0}s(n,n-2k-1)t^{n-2k-1}\nonumber\\
  &=&t^n\sum_{k\ge 0}s(n,n-2k)t^{-2k}+t^{n-1}\sum_{k\ge 0}s(n,n-2k-1)t^{-2k}\nonumber\\
  &=&t^nE_n(t^{-2})+t^{n-1}O_n(t^{-2}).
\end{eqnarray}
Combining \eqref{eq3} and \eqref{eq4}, we have
\begin{equation}\label{eq5}
t(t+1)\cdots(t+n-1)=t^nE_n(t^{-2})+t^{n-1}O_n(t^{-2}).
\end{equation}

Put \(t=iy\) into \eqref{eq5}, where \(y>0\), and multiply by \(i^{-n}\), we have
\begin{equation}\label{eq6}
  i^{-n}\prod_{j=0}^{n-1}(j+iy)
  =
  y^nE_n\left(-\frac1{y^2}\right)
  -
  iy^{n-1}O_n\left(-\frac1{y^2}\right).
\end{equation}
Therefore
\[
  O_n\left(-\frac1{y^2}\right)=0
\]
if and only if the left-hand side of \eqref{eq6}
is real.

A continuous choice of argument for the product in the left-hand side of \eqref{eq6} is
\[
  \arg(i^{-n}\prod_{j=0}^{n-1}(j+iy)) = -\frac{n\pi}{2}+\frac{\pi}{2}
  +
  \sum_{j=1}^{n-1}\arctan\frac{y}{j}.
\]
Consequently,
\[
  O_n\left(-\frac1{y^2}\right)=0
  \quad\Longleftrightarrow\quad
  \sum_{j=1}^{n-1}\arctan\frac{y}{j}
  \equiv
  \frac{(n-1)\pi}{2}
  \pmod{\pi}.
\]
The proof is complete.
\end{proof}

\begin{lemma}\label{lem3:2}
Let $A_N(y)=\sum\limits_{j=1}^{2N}\arctan\dfrac{y}{j}.$ We have
\[
  Z(\GP_{DP_{2N}}(x))
  =
  \left\{
    -\frac1{y_{N,m}^2}:
    1\le m\le N-1
  \right\},
\]
where \(y_{N,m}\) is the unique positive solution of
\(
  A_N(y)=m\pi,
\)
for each \(m=1,\dots,N-1\).
\end{lemma}

\begin{proof}
From Lemma \ref{lem3:1},
\[
  O_{2N+1}\left(-\frac1{y^2}\right)=0
  \quad\Longleftrightarrow\quad
  A_N(y)\in\pi\mathbb Z.
\]
Moreover,
\[
  A_N'(y)
  =
  \sum_{j=1}^{2N}\frac{j}{j^2+y^2}>0,
\]
and
\[
  \lim_{y\to 0^+} A_N(x)=0,\qquad \lim_{y\to +\infty} A_N(x)=N\pi.
\]
Thus, for each \(m=1,\dots,N-1\), there is a unique positive solution
\(y_{N,m}\) of
\[
  A_N(y)=m\pi.
\]
Since the degree of $O_{2N+1}$ is $N-1$,
these solutions give all zeros of $O_{2N+1}$.
The proof is complete.
\end{proof}

\begin{lemma}\label{lem3:3}
Let \(\{b_N\}_{N\ge1}\) be a strictly increasing sequence satisfying
\[
\lim_{N\to\infty}b_N=+\infty,
\qquad
\lim_{N\to\infty}(b_{N+1}-b_N)=0.
\]
Then there exist sequences of positive integers \(\{N_r\}_{r\ge1}\)and \(\{m_r\}_{r\ge1}\) such that
\[
N_r\longrightarrow\infty
\quad\text{as }r\to\infty,
\]
and
\[
\lim_{r\to\infty}(b_{N_r}-m_r\pi)=0,
\qquad
b_{N_r}-m_r\pi\ge0
\quad\text{for all sufficiently large }r.
\]
\end{lemma}

\begin{proof}
For each positive integer $r$, let $N_r$ be the smallest
positive integer satisfying
\[
b_{N_r}\ge r\pi,
\]
and set $m_r=r$. Such an integer $N_r$ exists because
$b_N\to+\infty$ as $N\to\infty$.

Since $b_N$ is strictly increasing and unbounded,
$N_r\to+\infty$ as $r\to\infty$. For all sufficiently large
$r$, we have $N_r\ge 2$. By the minimality of $N_r$,
\[
b_{N_r-1}<r\pi\le b_{N_r}.
\]
Consequently,
\[
0\le b_{N_r}-m_r\pi
=b_{N_r}-r\pi
<b_{N_r}-b_{N_r-1}.
\]
Since $N_r\to+\infty$ as $r\to\infty$ and
\[
\lim_{N\to\infty}(b_N-b_{N-1})=0,
\]
we obtain
\[
\lim_{r\to\infty}(b_{N_r}-m_r\pi)=0.
\]
This completes the proof.
\end{proof}

\begin{lemma}\label{lem3:4}
The set
\[
  \mathcal Y
  =
  \{y_{N,m}:N\ge 1,\ 1\le m\le N-1\}
\]
is dense in \((0,+\infty)\).
\end{lemma}

\begin{proof}
Fix \(y_0>0\) and let
\(
  b_N=A_N(y_0),~(N\geq 1).
\)
We firstly prove that the sequence
$\{b_N\}_{N\geq1}$ satisfies the conditions required in Lemma \ref{lem3:3}.
Because
\[
  b_{N+1}-b_N
  =
  \arctan\frac{y_0}{2N+1}
  +
  \arctan\frac{y_0}{2N+2},
\]
it is easy to see that $b_{N+1}-b_N>0$, i.e., $b_N$ is strictly increasing  and $\lim_{N\to\infty}(b_{N+1}-b_N)=0.$ To see that \(b_N\to +\infty\), choose \(J\) such that \(0<y_0/j\le 1\)
for all \(j\ge J\). Since \(\arctan u\ge u/2\) for \(0\le u\le 1\),
\[
  b_N
  \ge
  \frac{y_0}{2}\sum_{j=J}^{2N}\frac1j
  \longrightarrow\infty.
\]
Then, by Lemma \ref{lem3:3}, there are \(N_r\to\infty\) and integers
\(m_r\) such that
\[
  \delta_r
  :=
  A_{N_r}(y_0)-m_r\pi
  \ge 0,
  \qquad
  \delta_r\to 0.
\]
For all sufficiently large \(r\), \(1\le m_r\le N_r-1\). Let
\(y_r=y_{N_r,m_r}\), so that
\[
  A_{N_r}(y_r)=m_r\pi.
\]
Since \(A_{N_r}\) is strictly increasing, \(0<y_r\le y_0\).
By the mean value theorem,
\[
  \delta_r
  =
  A_{N_r}'(\eta_r)(y_0-y_r)
\]
for some \(\eta_r\in[y_r,y_0]\). Since
\[
  A_{N_r}'(\eta_r)
  \ge
  \frac1{1+\eta_r^2}
  \ge
  \frac1{1+y_0^2},
\]
we obtain
\[
  0\le y_0-y_r
  \le
  (1+y_0^2)\delta_r
  \longrightarrow0.
\]
Hence, for every \(y_0>0\), there exists a sequence of
\(y_{N_r,m_r}\) converging to \(y_0\). This establishes that the set of all such solutions is dense in \((0,+\infty)\).
\end{proof}

\begin{theorem}
$$\overline{
\bigcup_{n\geq1}Z(\GP_{DP_n}(x))}=(-\infty,0].
$$
\end{theorem}

\begin{proof}
From Lemma~\ref{lem3:4}, the set $\mathcal Y$ is dense in
$(0,\infty)$. By Lemma~\ref{lem3:2}, every element of
\(
  \bigcup_{N\ge 1} Z(\GP_{DP_{2N}}(x))
\)
is of the form $-1/y^2$ for some $y\in\mathcal Y$, and
conversely. Since the function $y\mapsto -1/y^2$ is a
homeomorphism from $(0,+\infty)$ onto $(-\infty,0)$, it
follows that
\(
  \bigcup_{N\ge 1} Z(\GP_{DP_{2N}}(x))
\)
is dense in $(-\infty,0)$.

We define
\[
  \mathcal Z
  :=
  \bigcup_{n\ge 1} Z(\GP_{DP_n}(x)).
\]
Since
\[
  \bigcup_{N\ge 1} Z(\GP_{DP_{2N}}(x))
  \subseteq \mathcal Z,
\]
we obtain
\[
  (-\infty,0]\subseteq\overline{\mathcal Z}.
\]
On the other hand, because all zeros of genus polynomials
of dipoles are negative real numbers,
\[
  \mathcal Z\subseteq(-\infty,0),
\]
and hence
\[
  \overline{\mathcal Z}\subseteq(-\infty,0].
\]
Therefore,
\[
  \overline{
    \bigcup_{n\ge 1} Z(\GP_{DP_n}(x))
  }
  =(-\infty,0].
\]
The proof is complete.
\end{proof}

\section*{Acknowledgements}

Yichao Chen is supported by National Natural Science Foundation of China  (No. 12271392). Yan Yang is supported by
National Natural Science Foundation of China (No. 12371350).

\section*{Declaration of AI usage}

The authors used AI systems as an auxiliary tool for mathematical
discussions and improving
the presentation of the manuscript.  The authors take full responsibility for the content of the manuscript.

\end{document}